\documentclass[reqno]{amsart}
\usepackage{amsmath, amsthm, amscd, amssymb, amsfonts, amsbsy}
\usepackage{mathrsfs}
\usepackage{pxfonts}
\usepackage{bbm}

\theoremstyle{plain}
\newtheorem{theorem}[equation]{Theorem}
\newtheorem{lemma}[equation]{Lemma}

\theoremstyle{definition}

\theoremstyle{remark}
\newtheorem{remark}[equation]{Remark}

\newcommand{\capacity}{\operatorname{cap}}
\newcommand{\supp}{\operatorname{supp}}

\numberwithin{equation}{section}

\newcommand{\bR}{\mathbb{R}}

\providecommand{\abs}[1]{\lvert#1\rvert}

\providecommand{\norm}[1]{\lVert#1\rVert}

\newcommand{\red}{\mathscr R}
\newcommand{\bal}{\hat{\mathscr R}}

\begin{document}

\title[Wiener criterion]{The Wiener criterion and a boundary estimate for the Laplace equation}

\author[S. Kim]{Seick Kim}
\address[S. Kim]{Department of Mathematics, Yonsei University, 50 Yonsei-Ro, Seodaemun-gu, Seoul 03722, Republic of Korea}
\email{kimseick@yonsei.ac.kr}
\thanks{S. Kim is supported by the National Research Foundation of Korea (NRF) under agreement NRF-2022R1A2C1003322.
S. Kim is also affiliated with the Intelligent Computational Science Institute (IN2CSI) at Yonsei University.}

\date{}


\begin{abstract}
We give a short potential-theoretic proof of the classical Wiener criterion for the Laplace equation, together with a quantitative boundary estimate.
The proof is based on relative reduced functions and applies to all dimensions $d\ge 2$.
\end{abstract}
\maketitle

\section{Introduction and main result}
We give a short proof of Wiener's criterion \cite{Wiener} for the Laplace equation, together with a quantitative boundary estimate of the type established by Maz'ya \cite{Maz63}.
Our proof is based on relative reduced functions and is closely related to the approach of Gr\"uter and Widman \cite{GW82}.
It treats necessity and sufficiency in a unified potential-theoretic framework in all dimensions $d\ge 2$.
This note is a companion to our paper \cite{Kim} on the heat equation.
The argument in the elliptic case is considerably simpler.
Unlike in the parabolic case, the purpose of this note is purely expository, and no claim of novelty is made for the results.

Let $\Omega\subset\bR^d$, $d\ge2$, be a bounded open set.
For $\varphi\in C(\partial\Omega)$, the upper Perron class $\mathcal U_\varphi^\Omega$ consists of all superharmonic functions $v$ in $\Omega$ that are bounded from below and satisfy
\[
\liminf_{\Omega\ni x\to y}v(x)\ge\varphi(y), \qquad y\in\partial\Omega.
\]
By the resolutivity of continuous boundary data (see \cite{Doob}), the Perron solution is given by $H_\varphi^\Omega=\inf_{v\in\mathcal U_\varphi^\Omega}v$.
A point $x_0\in\partial\Omega$ is regular if
\[
\lim_{\Omega\ni x\to x_0}H_\varphi^\Omega(x)=\varphi(x_0)
\]
for every $\varphi\in C(\partial\Omega)$.

Let $B\subset\bR^d$ be a ball and let $G_B$ denote the Green function for $-\Delta$ in $B$.
For a compact set $K\subset B$, define its relative capacity by
\[
\capacity(K;B)=\sup\left\{\mu(K):\mu\ge 0,\ \supp\mu\subset K,\; \int_K G_B(x,y)\,d\mu(y)\le 1\text{ in }B\right\},
\]
where $\mu$ ranges over Radon measures.

For $d\ge 3$, let $\Phi(x)=c_d \abs{x}^{2-d}$ be the fundamental solution of $-\Delta$.
The Newtonian capacity of a compact set $K\subset\bR^d$ is defined by
\[
\capacity(K)=\sup\{\mu(K):\mu\ge0,\ \supp\mu\subset K,\ \Phi*\mu\le1\text{ in }\bR^d\}.
\]
In this case, the standard comparison between the Green function and the fundamental solution gives
\begin{equation}	\label{eq1045tue}
\capacity(K)\le\capacity(K;B_{2r}(x_0)) \le C(d)\capacity(K)
\end{equation}
for every compact set $K\subset\overline B_r(x_0)$.

For $s\in\bR$, let $s_+=\max\{s,0\}$, and let $\lfloor s\rfloor$ and $\lceil s\rceil$ denote its floor and ceiling, respectively.

\begin{theorem}	\label{thm01}
Let $\Omega\subset\bR^d$, $d\ge 2$, be a bounded open set and $x_0\in\partial\Omega$.
For integers $j\ge 1$, set
\[
K_j=\Omega^\complement\cap\overline B_{2^{-j}}(x_0),\qquad \gamma_j=2^{j(d-2)}\capacity\left(K_j;B_{2^{1-j}}(x_0)\right).
\]
Set $\mathscr W_n=\sum_{j=1}^n\gamma_j$ for integers $n\ge 1$ and $\mathscr W_n=0$ for $n\le0$.
Then $x_0$ is regular for the Laplace equation in $\Omega$ if and only if
\begin{equation}	\label{eq1558thu}
\lim_{n\to\infty}\mathscr W_n=\sum_{j=1}^\infty\gamma_j=\sum_{j=1}^\infty 2^{j(d-2)}\capacity\left(\Omega^\complement\cap\overline B_{2^{-j}}(x_0);B_{2^{1-j}}(x_0)\right)=\infty.
\end{equation}
Moreover, for $\varphi\in C(\partial\Omega)$, define
\[
\omega_\varphi(x_0,r)=\sup_{\substack{y\in\partial\Omega\\\abs{y-x_0}\le r}}\abs{\varphi(y)-\varphi(x_0)},\qquad
N(x)=\left\lfloor\log_2\abs{x-x_0}^{-1}\right\rfloor.
\]
There exists $c=c(d)>0$ such that
\begin{equation}	\label{eq2059thu}
\abs{H_\varphi^\Omega(x)-\varphi(x_0)}\le\inf_{m\ge1}\left\{\omega_\varphi(x_0,2^{1-m})+2\norm{\varphi}_\infty\exp\left(-c\sum_{j=m}^{N(x)}\gamma_j\right)\right\}
\end{equation}
for every $x\in\Omega$, where the infimum is over positive integers $m$ and the sum is zero when $N(x)<m$.
In particular, there exist $C=C(d)>0$ and $c=c(d)>0$ such that
\begin{equation}	\label{eq1555thu}
\abs{H_\varphi^\Omega(x)-\varphi(x_0)} \le C\left\{\omega_\varphi(x_0,e^{-c\mathscr W_{N(x)}})+\norm{\varphi}_\infty e^{-c\mathscr W_{N(x)}}\right\}.
\end{equation}
\end{theorem}

\begin{remark}
If $x_0$ is regular, then $\mathscr W_{N(x)}\to\infty$ as $x\to x_0$, so \eqref{eq1555thu} gives an explicit modulus of continuity of $H_\varphi^\Omega$ at $x_0$.
For $d\ge 3$, combining \eqref{eq2059thu} with \eqref{eq1045tue} and using a dyadic decomposition, we obtain
\[
\abs{H_\varphi^\Omega(x)-\varphi(x_0)} \le C\left\{\omega_\varphi(x_0,r)+\norm{\varphi}_\infty \exp\left(-c\int_{\abs{x-x_0}}^r \frac{\capacity(\Omega^\complement\cap\overline B_t(x_0))}{t^{d-1}}\,dt\right)\right\}
\]
for every $x\in\Omega$ with $0<\abs{x-x_0}<r \le 1$.

If $\varphi$ vanishes near $x_0$, the preceding estimate recovers, for $d\ge 3$, an exponential boundary decay estimate of the type established by Maz'ya \cite{Maz63}.
For such $\varphi$, in all dimensions $d\ge2$, \eqref{eq2059thu} gives
\[
\abs{H_\varphi^\Omega(x)}\lesssim e^{-c\mathscr W_{N(x)}}.
\]
In particular, $H_\varphi^\Omega$ is Dini continuous at $x_0$ if $\sum_{n=1}^\infty e^{-c\mathscr W_n}<\infty$, and H\"older continuous at $x_0$ if
\begin{equation}	\label{eq2316fri}
\capacity(\Omega^\complement\cap\overline B_s(x_0); B_{2s}(x_0))\ge\sigma s^{d-2}
\end{equation}
for some $\sigma>0$ and all sufficiently small $s>0$.

More generally, under \eqref{eq2316fri}, $\alpha$-H\"older continuity of $\varphi$ at $x_0$, where $\alpha\in(0,1]$, implies $\beta$-H\"older continuity of $H_\varphi^\Omega$ at $x_0$ for some $\beta\in(0,\alpha)$.
Condition \eqref{eq2316fri} holds, for instance, if $\abs{\Omega^\complement\cap\overline B_s(x_0)}\ge\delta s^d$ for some $\delta>0$ and all sufficiently small $s>0$, since $\capacity(K;B_{2s}(x_0))\ge c(d)s^{-2}\abs{K}$ for any compact set $K\subset\overline B_s(x_0)$.
\end{remark}

The capacitary estimate is established in Section~\ref{sec2} and used in Section~\ref{sec3} to prove Theorem~\ref{thm01}.
\section{A capacitary estimate}\label{sec2}
For a compact set $K\subset B$, define its reduced function relative to $B$ by
\[
\red_K^B=\inf\{v\ge0:v\text{ is superharmonic in }B,\ v\ge1\text{ on }K\},
\]
and denote its lower semicontinuous regularization by $\bal_K^B$.
Recall from classical potential theory (see \cite{Doob}) that
\[
0\le\bal_K^B\le\red_K^B\le1,\qquad \red_K^B=1\text{ on }K.
\]
Moreover, $\bal_K^B$ is harmonic in $B\setminus K$ and vanishes continuously on $\partial B$.
There exists an equilibrium measure $\mu_K^B\ge0$ supported on $K$ such that
\begin{equation}	\label{eq1543thu}
\bal_K^B(x)=\int_K G_B(x,y)\,d\mu_K^B(y),\qquad \mu_K^B(K)=\capacity(K;B).
\end{equation}

By translation invariance, we assume $x_0=0$ in the rest of the paper and write $B_r=B_r(0)$.
By scaling and monotonicity of capacity,
\[
\gamma_j\le\capacity(\overline B_1;B_2)=:\gamma_\ast(d),\qquad j\ge 1.
\]

\begin{lemma}\label{lem01}
There exists $c=c(d)>0$ such that for integers $1\le m\le N$,
\[
\sup_{B_{2^{-N}}}\left(1-\bal_{K_m}^{B_{2^{1-m}}}\right)
\le\exp\left(-c\sum_{j=m}^N\gamma_j\right).
\]
\end{lemma}

\begin{proof}
By scaling and positivity of the Green function in $B_2$, there exists $c=c(d)>0$ such that
\[
G_{B_{2^{1-j}}}(x,y)\ge c2^{j(d-2)},\qquad x,y\in\overline B_{2^{-j}}.
\]
Thus \eqref{eq1543thu} gives
\[
\bal_{K_j}^{B_{2^{1-j}}}\ge c\gamma_j\qquad \text{in }\;B_{2^{-j}}.
\]
Decreasing $c$ if necessary, we may assume that $c\gamma_\ast\le1/2$.

Since $\min\{v,1\}$ is admissible for $\red_{K_m}^{B_{2^{1-m}}}$ whenever $v$ is, we may restrict ourselves to superharmonic functions $v$ in $B_{2^{1-m}}$ satisfying $0\le v\le 1$ and $v=1$ on $K_m$.
Set
\[
M_j=\sup_{B_{2^{-j}}}(1-v),\qquad j\ge m-1.
\]
For $j\ge m$ with $M_{j-1}>0$, the function
\[
\frac{v-1+M_{j-1}}{M_{j-1}}
\]
is nonnegative and superharmonic in $B_{2^{1-j}}$ and is identically $1$ on $K_j$, since $K_j\subset K_m$.
By the definition of the reduced function,
\[
1-v\le M_{j-1}\left(1-\bal_{K_j}^{B_{2^{1-j}}}\right)\qquad\text{in } B_{2^{1-j}}.
\]
Consequently, $M_j\le(1-c\gamma_j)M_{j-1}$, which also holds if $M_{j-1}=0$.
Iterating this inequality and using $M_{m-1}\le 1$ and $1-t\le e^{-t}$ for $t\ge 0$, we obtain
\[
M_N \le \prod_{j=m}^N(1-c\gamma_j)\le\exp\left(-c\sum_{j=m}^N \gamma_j\right).
\]
Taking the infimum over admissible $v$ gives
\[
\red_{K_m}^{B_{2^{1-m}}} \ge1-\exp\left(-c\sum_{j=m}^N \gamma_j\right) \qquad\text{in } \; B_{2^{-N}}.
\]
The same lower bound holds for its lower semicontinuous regularization.
\end{proof}

The multiplicative estimate underlying the preceding proof is already present in Wiener's original argument \cite{Wiener}, although an explicit modulus
of boundary continuity was not given there.
\section{Proof of the main theorem}	\label{sec3}
\begin{proof}[Proof of Theorem~\ref{thm01}]
Recall that we have assumed $x_0=0$ by translation invariance.
First, we prove necessity.
Fix $R>1$ such that $\overline\Omega\subset B_R$ and denote by $\mu_m$ the equilibrium measure of $K_m$ relative to $B_R$.
Since $\bal_{K_m}^{B_R}\le1$ and $\inf_{y\in K_m}G_{B_R}(0,y)\to\infty$ as $m\to\infty$, we have $\mu_m(K_m)\to 0$.
By domain monotonicity of the Green function, the restriction of $\mu_m$ to $K_j$ is admissible for $\capacity(K_j;B_{2^{1-j}})$.
Thus
\[
2^{j(d-2)}\mu_m(K_j)\le\gamma_j,\qquad j\ge 1.
\]
The Green function with pole at $0$ is given by
\[
G_{B_R}(0,y)=
\begin{cases}
c_d \left(\abs{y}^{2-d}-R^{2-d}\right),&d\ge3,\\[2pt]
(2\pi)^{-1}\log(R/\abs{y}),&d=2,
\end{cases}
\]
where $c_d>0$ is the normalization constant of the fundamental solution of $-\Delta$.
In particular, for $0<\abs{y}\le 1/2$,
\[
G_{B_R}(0,y)\le C(d,R) \sum_{j=1}^\infty 2^{j(d-2)} \mathbbm{1}_{\overline B_{2^{-j}}}(y).
\]
Since $G_{B_R}(0,0)=\infty$ and $\bal_{K_m}^{B_R}(0)\le 1$, we have $\mu_m(\{0\})=0$.
Thus \eqref{eq1543thu} and Tonelli's theorem give, for every integer $j_0\ge 1$,
\[
\begin{aligned}
\bal_{K_m}^{B_R}(0) &\le C(d,R)\sum_{j=1}^\infty 2^{j(d-2)}\mu_m(K_j)\\
&\le C(d,R,j_0)\,\mu_m(K_m)+C(d,R)\sum_{j=j_0}^\infty\gamma_j.
\end{aligned}
\]
Suppose that $\sum_{j=1}^\infty\gamma_j<\infty$.
Choosing $j_0$ sufficiently large and then $m$ sufficiently large, we obtain $\bal_{K_m}^{B_R}(0)<1$.
For such $m$, set
\[
f(y)=(1-2^m\abs{y})_+,\qquad y\in\partial\Omega.
\]
If $v$ is admissible for $\red_{K_m}^{B_R}$, then $v\vert_\Omega\in\mathcal U_f^\Omega$.
Hence $H_f^\Omega\le\red_{K_m}^{B_R}$ in $\Omega$.
Since $\bal_{K_m}^{B_R}(0)<1$ and $\red_{K_m}^{B_R}=1$ on $K_m$, there exists a sequence $\{x_i\}$ in $\Omega$ such that $x_i\to 0$ and
\[
\lim_{i\to\infty}\red_{K_m}^{B_R}(x_i)=\bal_{K_m}^{B_R}(0)<1.
\]
As $f(0)=1$, we conclude that $x_0=0$ is irregular.

To prove \eqref{eq2059thu}, set
\[
v_m=\begin{cases}
1-\bal_{K_m}^{B_{2^{1-m}}},&\text{in }B_{2^{1-m}},\\
1,&\text{in }B_{2^{1-m}}^\complement.
\end{cases}
\]
Since $0\le v_m\le1$, $v_m$ is harmonic in $\Omega\cap B_{2^{1-m}}$, and $v_m$ extends continuously to $\partial B_{2^{1-m}}$ with value $1$, the pasting lemma implies that $v_m$ is superharmonic in $\Omega$.

For $N=N(x)\ge m$, we have $\abs{x}\le2^{-N}$.
Thus Lemma~\ref{lem01} and the continuity of $v_m$ in $\Omega$ give
\begin{equation}	\label{eq1553thu}
v_m(x)\le\exp\left(-c\sum_{j=m}^N\gamma_j\right).
\end{equation}
The same estimate holds for $N<m$, since $v_m\le1$ and the sum is empty.

The function $\omega_\varphi(0,2^{1-m})+2\norm{\varphi}_\infty v_m$ belongs to both $\mathcal U_{\varphi-\varphi(0)}^\Omega$ and $\mathcal U_{\varphi(0)-\varphi}^\Omega$.
Hence, by Perron comparison and \eqref{eq1553thu}, we obtain \eqref{eq2059thu}.

Since $\gamma_j\le\gamma_\ast$, we have
\[
\sum_{j=m}^{N(x)}\gamma_j\ge\mathscr W_{N(x)}-(m-1)\gamma_\ast.
\]
Thus \eqref{eq2059thu} gives
\begin{equation}	\label{eq1546thu}
\abs{H_\varphi^\Omega(x)-\varphi(0)} \le
\inf_{m\ge1}\left\{\omega_\varphi(0,2^{1-m})+2\norm{\varphi}_\infty\exp(C_1(m-1)-c\mathscr W_{N(x)})\right\},
\end{equation}
where $C_1=c\gamma_\ast$.

Taking $m=1+\lceil c\mathscr W_{N(x)}/(2C_1)\rceil$, we have
\[
2^{1-m}\le e^{-\kappa\mathscr W_{N(x)}},\qquad
C_1(m-1)-c\mathscr W_{N(x)} \le C_1-\frac c2\,\mathscr W_{N(x)},
\]
where $\kappa=c\log 2/(2C_1)$.
Substituting these bounds into \eqref{eq1546thu} and using the monotonicity of $\omega_\varphi(0,\cdot)$, we obtain \eqref{eq1555thu} with $C=2e^{C_1}$ and $c$ replaced by $\min\{\kappa,c/2\}$.

If \eqref{eq1558thu} holds, then $\mathscr W_{N(x)}\to\infty$ as $x\to0$, so the right-hand side of \eqref{eq1555thu} tends to zero.
Hence $x_0=0$ is regular.
\end{proof}
\enlargethispage{\baselineskip}

\end{document}